\documentclass{amsart}
\usepackage{graphicx, amssymb,tikz} 
\usepackage{amsfonts,amsmath,amsthm,amssymb,amscd,latexsym,enumerate,etoolbox,mathrsfs,comment, graphicx}
\usepackage[all]{xy}
\usepackage{thmtools, thm-restate}
\usepackage{comment}
\usetikzlibrary{cd}

\newcommand{\R}{\mathbb{R}}
\newcommand{\C}{\mathbb{C}} 
\newcommand{\N}{\mathbb{N}}

\newcommand{\Z}{{\mathbb Z}}
\newcommand{\Q}{{\mathbb Q}}

\newcommand{\G}{\mathcal{G}}

\renewcommand{\phi}{\varphi}

\DeclareMathOperator{\id}{id}

\DeclareMathOperator{\im}{im}

\newcommand{\set}[1]{\left\{#1\right\}}
\newcommand{\st}{\,\middle\vert\,}
\newcommand{\gen}[1]{\left<#1\right>}

\theoremstyle{plain}
   \newtheorem*{theorem*}{Theorem}
    \newtheorem{theorem}{Theorem}[section]
    \newtheorem{lemma}[theorem]{Lemma}
    \newtheorem{corollary}[theorem]{Corollary}
    \newtheorem{proposition}[theorem]{Proposition}
    
\theoremstyle{definition}
    \newtheorem{definition}[theorem]{Definition}
    \newtheorem{example}[theorem]{Example}

    \newtheorem{remark}[theorem]{Remark}
    
        \newtheorem{question}[theorem]{Question}
\theoremstyle{remark}

\title[C$^*$-algebras, flat manifolds, and dynamics]{C$^*$-algebras associated to minimal and hyperbolic integer actions on flat manifolds}
\author[Chaiser et al.]{Rachel Chaiser, Robin J. Deeley, Jacob Mcconnell, Maggie Reardon, Austin Walsh, James Woodcock}
\address{Chaiser, Vassar College, 124 Raymond Avenue, Box 257
Poughkeepsie, New York 12604-0257}
\address{Deeley, Walsh, Woodcock, University of Colorado Boulder
Campus Box 395,
Boulder, CO 80309-0395, USA}
\address{Mcconnell, University of Wyoming, 1000 E. University Ave
Laramie, WY 82071}
\address{Reardon, University of Wisconsin Platteville, 1 University Plaza Stop 1, Platteville, Wisconsin 53818-3099 }
\date{\today}

\thanks{This work was partially supported by NSF Grant DMS 2247424, Simons Foundation Gift MP-TSM-00002896, and by the CU Boulder Department of Mathematics in the context of its internal Research For Undergraduates program during the summer of 2025.}

\begin{document}
\begin{abstract}
    The $C^*$-algebras associated with two types of dynamical systems are studied. The first type is minimal homeomorphisms (and diffeomorphisms) on flat manifolds. The second type is solenoids obtained from locally expanding self-covers on flat manifolds. These solenoids are examples of Smale spaces. The main results center on computing the $K$-theory and more generally the Elliott invariant for the relevant $C^*$-algebras. These computations then lead to results concerning the existence of minimal homeomorphisms on flat manifolds, the HK-conjecture, an isomorphism between the stable and unstable algebras after tensoring with the universal UHF-algebra, among other results.
\end{abstract}

\maketitle

\section{Introduction}
By a flat manifold, we mean a closed, connected, Riemannian flat manifold. This class of manifolds is particularly well understood and has a number of desirable properties. In particular, they are quotients of $\R^n$ by very nice actions of torsion free subgroups of the group of rigid motions (see Section \ref{sec:flat} or \cite{Cha:flat} for more). The goal of the present paper is to study $C^*$-algebras associated with particular dynamical systems on flat manifolds. There are two types of dynamical systems of interest in the present paper. 

The first class is minimal homeomorphisms (and diffeomorphisms) on flat manifolds. For these systems the relevant $C^*$-algebra is the crossed product algebra. Minimality is equivalent to the crossed product being simple. Furthermore, the crossed product algebra for a minimal homeomorphism on a flat manifold fits within the classification program. Specifically, in this case, the crossed product algebra is separable, simple, unital, nuclear, $\mathcal{Z}$-stable because the underlying space is finite dimensional \cite{EllNiu:MeanDimZero, Lin:MinDyn}, and satisfies the UCT because the relevant groupoid is amenable \cite{Tu:Groupoids}.

Based on the nice structure of these algebras, it is interesting to determine which flat manifolds admit a minimal homeomorphism and to compute the $K$-theory (and more generally the Elliott invariant) of the crossed product algebra for such systems. The first goal of the paper is to partially answer the existence question:

\begin{theorem}
    Suppose that $M$ is a flat manifold. Then $M$ admits a smooth locally free $S^1$-action if and only if the first Betti number of $M$ is non-zero. In particular, if $M$ is a flat manifold with non-zero first Betti number, then it admits a minimal diffeomorphism.
\end{theorem}
The first part of this result follows from work of Conner, Montgomery, Raymond, etc. \cite{ConMon, CR}, but we include a proof for completeness, see Remark \ref{rem:CirAct}. The second part follows from the first and a result of Fathi--Herman \cite{FatHer:Diffeo}. 

This existence result (somewhat imprecisely) says that many flat manifolds admit a minimal homeomorphism, in fact, a minimal uniquely ergodic diffeomorphism homotopic to the identity. More precisely, in low dimensions, we have the following. It is well-known that the circle, torus, and Klein bottle admit minimal diffeomorphisms, and they are the only flat manifolds of dimension at most two. Based on our result, nine of the ten three dimensional and 70 of the 74 four dimensional flat manifolds admit minimal (uniquely ergodic) diffeomorphisms (that are homotopic to the identity). It is an interesting open problem whether the Hantzsche--Wendt manifold, the one three dimensional flat manifold that does not admit a locally free circle action, admits a minimal homeomorphism. In fact, it seems to the authors that the Hantzsche--Wendt manifold is the most basic example of a closed manifold where the question of whether it admits a minimal homeomorphism is open.

Based on the above existence result there are many examples to consider. We discuss the $K$-theory of the crossed products obtained from such examples. In addition, when the flat manifold admits a free (rather than just locally free) $S^1$-action, then we can use results from \cite{DPS:min} to vary (to some degree) the map on $K$-theory induced from the minimal diffeomorphism. The prototypical example is when the flat manifold is of the form $S^1 \times M$ where $M$ is some flat manifold.

A sample result, see Example \ref{ex:flaHomId} and Theorem \ref{thm:minTraces}, is the following:

\begin{theorem}
    Suppose that $M$ is a flat manifold of dimension greater than or equal to two with non-zero first Betti number and $T$ is a Choquet simplex. Then, there exists a minimal homeomorphism $\varphi: M \rightarrow M$ such that
    \begin{enumerate}
        \item $K_0(C(M)\rtimes \Z) \cong K_1(C(M) \rtimes\Z) \cong K^0(M) \oplus K^1(M)$ and
        \item the trace space of $C(M)\rtimes \Z$ is $T$.
    \end{enumerate}
    where $C(M)\rtimes \Z$ denotes the crossed product associated to $(M, \varphi)$.
\end{theorem}

The second type of dynamical system of interest are solenoids associated with expanding endomorphisms (also called locally expanding self-covers, see Definition \ref{def:ExpEnd} and the discussion following it) on flat manifolds. By the main result of \cite{EptShu:ExpFla}, each flat manifold admits an expanding endomorphism. Thus, there are many examples. The solenoids obtained in this way are examples of Smale spaces, a class of hyperbolic dynamical system \cite{Rue:ThermForm}. Associated to a Smale space there are number of interesting $C^*$-algebras \cite{Put:C*Smale, PutSpi:Smale, Rue:NCAlgs}. These $C^*$-algebras fit within the classification program \cite{DS:NucDimSmale, DGY:SmaPro}, and hence it is again interesting to compute the $K$-theory and more generally the Elliott invariant of such algebras. One of these algebras (the unstable algebra) is Morita equivalent to the crossed product algebra obtained from the odometer actions associated with the expanding endomorphism. For more on odometers, see \cite{Dee:HK, Sca:HK}. 

Our main result on the Elliott invariant of this class of Smale space $C^*$-algebras is the following:

\begin{theorem}
    Suppose that $M$ is a flat manifold and $g: M \rightarrow M$ is a locally expanding self-cover. In particular, $g$ is an $n$-fold cover for some $n>1$. Also let $S$ and $U$ be the stable and unstable $C^*$-algebras associated to the Smale space obtained from the solenoid associated to $(M, g)$. Then 
\begin{enumerate}
    \item $K_0(S) \cong \Z[1/n] \oplus G_1$ for some abelian group $G_1$ and 
    \[ K^+_0(S)= \{ (a, b) \in \Z[1/n] \oplus G_1 \mid a>0\}\cup \{ (0,0) \}, \]
    \item $K_0(U) \cong \Z[1/n] \oplus G_2$ for some abelian group $G_2$ and 
    \[ K^+_0(U)= \{ (a, b) \in \Z[1/n] \oplus G_2 \mid a>0\}\cup \{ (0,0) \}. \]
\end{enumerate}
\end{theorem}
A consequence of the results above is a proof that for this class of Smale spaces $S\otimes D \cong U\otimes D$, where $D$ is the universal UHF-algebra, see Corollary \ref{cor:IsoD}. Examples where $S\not\cong U$ are given in Examples \ref{Ex:NotIso1} and \ref{Ex:NotIso2}. The second listed author has a proof that for any mixing Smale space $S\otimes D \cong U\otimes D$, but this is currently being written up.

Of particular interest in this context is the HK-conjecture \cite{Mat:HK}, which predicts a strong relationship between $K$-theory and groupoid homology. The principal counterexamples to the HK-conjecture in \cite{Dee:HK, Cha:HK} are constructed from expanding endomorphisms on flat manifolds. We note that a non-principal counterexample to the HK-conjecture came first in \cite{Sca:HK}. One goal of the paper is to provide a more systematic approach to the principal counterexamples in low dimensions. In particular, we obtain for the first time an explicit computation of the $K$-theory and groupoid homology of a principal counterexample to the HK-conjecture (the relevant counterexample is the one from \cite{Cha:HK}). 

These counterexamples to the HK-conjecture are constructed from a particular class of flat manifolds called real Bott manifolds. As a sample result, we obtain a counterexample to the HK-conjecture where the real Bott manifold is orientable and has dimension five. The result is extended to dimensions greater than or equal to five as follows. It is also worth noting that the term HK-good is defined in \cite{DeeWil:HKgood} and in the context of the present paper is only used in the statement of the next theorem (in the main body of the paper this result appears as Theorem \ref{thm:NotHKgood}). In this theorem, the groupoid not being HK-good follows by showing the conclusion of the HK-conjecture fails. The reason we use the term HK-good is because the hypotheses of the HK-conjecture do not hold for the stable groupoid associated to the relevant solenoid; the hypotheses of the HK-conjecture do hold for the unstable groupoid associated to the relevant solenoid. 

\begin{theorem}
    For each $d\ge 5$, there exists a $d$-dimensional orientable real Bott manifold and locally expanding self-cover such that the associated odometer groupoid and the unstable groupoid are each principal counterexamples to the HK-conjecture. In addition, the stable algebra associated to this system is not HK-good.
\end{theorem}

In the case of expanding endomorphisms, this paper builds on the results in \cite{Cha:HK, Dee:REU, Dee:HK}, so the reader would benefit from reviewing one or all of these papers before starting the present paper. We have assumed the reader is somewhat familiar with the crossed product construction and Smale space $C^*$-algebras. However, the reader only interested in results for odometer actions (but not Smale spaces) should find those results accessible. The reader will notice that we have not introduced groupoid homology. This choice is based on Theorem \ref{thm:KandHcompFlat}, which relates the groupoid homology of interest in the paper to classical invariants. \\

\noindent {\bf AI statement: }The results of this paper were obtained before the wide spread use of AI in mathematics. LLMs were only used in the context of standard web searches (e.g., to find references). LLMs were not used for the mathematical arguments.

\section{Background}

\subsection{Flat manifolds and real Bott manifolds} \label{sec:flat}
A \emph{flat manifold} is a quotient $\R^n/G$ where $G$ is a cocompact, discrete, torsion free subgroup of $O(n)\ltimes \R^n$ that acts freely and properly on $\R^n$. Such a manifold is a closed, connected, Riemannian flat manifold with fundamental group $G$. The fundamental groups of flat manifolds are the so-called {\it Bieberbach groups}. The fundamental group $G$ fits into a short exact sequence
\[0 \to \Z^n \to G \to F \to 0,\]
where $F$ is a finite group called the \emph{holonomy} group of the manifold. In this case, the integer lattice is given by the set of pure translations $\Z^n\cong \set{(I,v)\in G}$, and the holonomy group is $F=\set{A\in O(n) \st (A,v)\in G } \cong G/\Z^n$.

The reader can see \cite{Cha:flat} for an introduction to the basic theory of flat manifolds. 

We are also interested in a particular class of flat manifolds called real Bott manifolds. A \emph{real Bott manifold} is the total space of a sequence of $\R P^1$ bundles
\begin{center}
\begin{tikzcd}[column sep=2em]
M_n \arrow[r, "\R P^1"] & M_{n-1} \arrow[r, "\R P^1"] & \cdots \arrow[r, "\R P^1"] & M_2 \arrow[r, "\R P^1"] & S^1 \arrow[r, "\R P^1"] & pt
\end{tikzcd}
\end{center}
such that at each stage $M_j\to M_{j-1}$ is the projectivization of a real vector bundle of the form $L_{j-1}\oplus \underline{\R}$ over $M_{j-1}$, where $\underline{\R}$ is the trivial line bundle and $L_{j-1}$ is any real line bundle over $M_{j-1}$. At each stage, the choice of line bundle $L_{j-1}$ is determined by its Stiefel--Whitney class $w_1(L_{j-1})\in H^1(M_{j-1};\Z_2)\cong \Z_2^{j-1}$. By lining these column vectors up in $j$-ascending order and padding the bottoms with zeroes, one obtains an $n\times n$ strictly upper-triangular binary matrix that encodes the original real Bott manifold. This matrix is called a \emph{Bott matrix}, and given a Bott matrix $A$ one can reverse this construction to recover the original real Bott manifold, which we then denote by $M(A)$. Much of the structure of $M(A)$ can be determined from the matrix $A$. The relevant facts are listed in Section \ref{subsec:considerations}, and examples of flat manifolds and real Bott manifolds can be found in Section \ref{subsec:examples}. We refer the reader to \cite{KM} for more on real Bott manifolds.

\subsection{Dynamics}
We are interested in two classes of dynamical systems: minimal homeomorphisms and solenoids obtained from expanding endomorphisms in the sense of Shub \cite{Shu:ExpEnd}. In this short section, we introduce the basic theory of both. The reader can find more on minimal homeomorphisms in, for example, \cite{FatHer:Diffeo, DPS:min} and more on expanding endomorphisms in, for example, \cite{Shu:ExpEnd, EptShu:ExpFla}. It is worth noting from the start that the solenoid associated to an expanding endomorphism is a Smale space \cite{Rue:ThermForm}.

\begin{definition}
    Suppose that $M$ is a compact metric space. A homeomorphism $\varphi : M \rightarrow M$ is called {\it minimal} if the only $\varphi$-invariant closed subsets of $M$ are the empty set and $M$. 
\end{definition}
A prototypical example of a minimal homeomorphism is irrational rotation on the circle. Compare this to rational rotation on the circle, which is not a minimal homeomorphism. For other examples, a sphere of dimension $n$ admits a minimal homeomorphism if and only if $n$ is odd. That even dimensional spheres do not admit minimal homeomorphism follows since their Euler characteristic is two and Fuller's result \cite{Ful:PerPts}. The fact that odd dimensional spheres admit a minimal homeomorphism follows from a result of Fathi and Herman in \cite{FatHer:Diffeo} (this result is stated below as Theorem \ref{thm:FatHer}).

\begin{definition} \label{def:ExpEnd}
    Suppose that $M$ is a closed, Riemannian manifold with a fixed Riemannian metric $||\cdot||$. A smooth map $g: M \rightarrow M$ is called an {\it expanding endomorphism} (also called a locally expanding self-cover, see below) if $g$ is onto and there exists $C>0$ and $\lambda>1$ such that $|| Tg^k v || \ge C\lambda^k ||v ||$ for each $v \in TM$ and strictly positive integer $k$.
\end{definition}
We note that the property of $g$ being expanding is independent of the choice of metric (although the particular constants $C$ and $\lambda$ depend on the choice of metric), see \cite{Shu:ExpEnd} for details.

Suppose that $g: M \rightarrow M$ is an expanding endomorphism. Then, by \cite[Proposition 3]{Shu:ExpEnd}, $g$ is an $n$-fold cover for some $n \ge 2$, and by \cite[Theorem 1]{Shu:ExpEnd}, $g$ has a fixed point. Therefore, we will refer to an expanding endomorphism as a {\it locally expanding self-cover}. As an example of a locally expanding self-cover, consider the two-fold self-cover of the circle. In contrast, the two-fold self-cover of the two-torus is not an expanding endomorphism. However, there is a four-fold self-cover of the two-torus that is an expanding endomorphism. 

Notably, an expanding endomorphism $g$ is not a homeomorphism. As such, we construct the solenoid associated with $g: M \rightarrow M$. Let 
\[
X=\{ (y_0, y_1, y_2, \ldots ) \mid y_i \in M \hbox{ and }g(y_{i+1})=y_i \} 
\]
and $\varphi: X \rightarrow X$ be defined via
\[
(y_0, y_1, y_2, \ldots ) \mapsto (g(y_0), g(y_1), g(y_2), \ldots).
\]
One can show that $\varphi$ is a homeomorphism. In particular, using the definition of the space $X$, we have that $\varphi(y_0, y_1, y_2, \ldots )= (g(y_0), y_0, y_1,\ldots)$. Hence, the inverse of $\varphi$ is the map 
\[(y_0, y_1, y_2, \ldots ) \mapsto (y_1, y_2, \ldots).\]
The pair $(X, \varphi)$ is a Smale space. For more on this fact and Smale spaces in general, see \cite{Rue:ThermForm, Wie:SmaleLimits}.

\subsection{Groupoids and C$^*$-algebras}
Suppose that $X$ is a compact metric space and $\varphi: X \rightarrow X$ is a homeomorphism. Associated to the pair $(X, \varphi)$ is the crossed product groupoid and its associated $C^*$-algebra. The reader can find details on the construction in for example \cite{Bla:k-theory}. As mentioned in the introduction, when $(X, \varphi)$ is minimal, the crossed product algebra is simple and is of interest from the perspective of the classification program. 

Important for us is the Pimsner--Voiculescu exact sequence \cite{Pimsner1980} (also see \cite{Bla:k-theory}), given below, that often allows one to compute the $K$-theory of the crossed product from the inputted space and homeomorphism.
\begin{displaymath} 
\xymatrix{
K^0(X) \ar[r]^-{\id-\varphi_*} & K^0(X) \ar[r]  &  K_0(C(X) \rtimes_{\varphi} \Z)  \ar[d]^{\partial_{\text{PV}}}\\
 K_1(C(X) \rtimes_{\varphi} \Z) \ar[u]^{\partial_{\text{PV}}}  &  K^1(X) \ar[l]  & K^1(X) \ar[l]_-{\id-\varphi_*}}
\end{displaymath}

When $(X, \varphi)$ is a Smale space then, in part because $(X, \varphi)$ is not minimal, there are other $C^*$-algebras that are of interest. These algebras were introduced by Ruelle \cite{Rue:NCAlgs} and Putnam \cite{Put:C*Smale} and were refined in \cite{PutSpi:Smale}. There are six algebras to consider and each algebra is obtained from a groupoid $C^*$-algebra.

 The relevant algebras are the stable algebra $S$, the unstable algebra $U$, the homoclinic algebra $H$, and each of these crossed by the action induced by $\varphi$, which are denoted by $ S\rtimes_{\varphi} \Z$, $U \rtimes_{\varphi} \Z$, and $H\rtimes_{\varphi} \Z$. 

 As mentioned these $C^*$-algebras are obtained from groupoids. We briefly recall the notation and construction here, but the reader should see \cite{Put:C*Smale, PutSpi:Smale} or \cite{DS:NucDimSmale} for more. Let $(X, \varphi)$ be the solenoid associated to $(M, g)$.  We have the following equivalence relations on $X$:
 \begin{enumerate}
     \item $x \sim_s y$ when $\lim_{n\rightarrow \infty} d(\varphi^n(x), \varphi^n(y))=0$
     \item $x \sim_u y$ when $\lim_{n\rightarrow -\infty} d(\varphi^n(x), \varphi^n(y))=0$
     \item $x \sim_h y$ when $x\sim_s y$ and $x\sim_u y$.
 \end{enumerate}
Let $P$ be a fixed point of $g: M \rightarrow M$. We note that a general mixing Smale space may not have a fixed point, but the solenoids we consider always do. Then 
\begin{align*}
    G^s(P) & = \{(x, y) \mid x\sim_s y, x \sim_u P, y \sim_u P \} \\
    G^u(P) & = \{(x, y) \mid x\sim_u y, x \sim_s P, y \sim_s P \}
\end{align*}
In \cite{PutSpi:Smale}, these groupoids are given an \'etale topology and $S=C^*(G^s(P))$ and $U=C^*(G^u(P))$ where we note that changing the choice of fixed point leads to an isomorphic $C^*$-algebra.

The $K$-theory of these algebras in the case of the solenoids we are interested in can be (in principle) computed from the inputs. We summarize this fact in one result, although it relies on the work of many people (such as \cite{Dee:REU, Nek:SelfSmale, Put:C*Smale, Tho:HomHetExpDyn}).

\begin{theorem} \label{thm:KandHcompFlat}
Let $M$ be a flat manifold and $g : M\rightarrow M$ a locally expanding self-cover. Additionally, let $G^s(P)$ be the stable groupoid and $G^u(P)$ be the unstable groupoid obtained from the solenoid associated to $(M, g)$. Then 
\begin{enumerate}
\item For the stable groupoid, we have \[  K_*(C^*(G^s(P))) \cong \varinjlim ( K^*(M), t_{{\rm K-theory}}) \hbox { and }  H_*(G^s(P)) \cong \varinjlim ( H^*(M), t_{{\rm cohomology}}) \]
where $t_{{\rm K-theory}}$ is the transfer map in $K$-theory associated to $g$ and $t_{{\rm cohomology}}$ is the transfer map in cohomology associated to $g$;
\item For the unstable groupoid, we have \[  K_*(C^*(G^u(P))) \cong \varinjlim ( K_*(M), t_{{\rm K-homology}}) \hbox { and }  H_*(G^u(P)) \cong \varinjlim ( H_*(M), t_{{\rm homology}}) \]
where $t_{{\rm K-homology}}$ is the transfer map in $K$-homology associated to $g$ and $t_{{\rm homology}}$ is the transfer map in homology associated to $g$.
\item The homoclinic groupoid is Morita equivalent to $G^s(P) \times G^u(P)$ and hence both the $K$-theory of the $C^*$-algebras and groupoid homology can be computed using the K\"unneth formula.
\item The $K$-theory and groupoid homology of the crossed products can be computed using the Pimsner--Voiculescu exact sequence and its groupoid homology analogue (see, for example, \cite{DeeWil:HKgood}).
\item The unstable groupoid is Morita equivalent to the odometer groupoid obtained from $(M, g)$. 
\end{enumerate}
\end{theorem}

The previous theorem reduces the study of the groupoid homology to understanding the (co)homology of the flat manifold and the transfer map associated to the self-cover. It similarly reduces the study of the $K$-theory of the $C^*$-algebras to understanding the $K$-theory and $K$-homology of the flat manifold and the transfer map. As such, we will not need to introduce groupoid homology. The interested reader can find details of its definition and basic properties in \cite{Mat:HK}.

We will use a variant of the main result of \cite{EptShu:ExpFla} (see also \cite{Cha:HK, Dee:HK}) which says, somewhat informally, that we can pick $g$ such that the inductive limit in homology does not ``kill" the torsion elements. 
\begin{theorem} \label{mainResultTorsion}
Suppose $M$ is a flat manifold. Then there exists a locally expanding self-cover $g: M \rightarrow M$ such that the transfer map on (co)homology is an isomorphism on the torsion subgroups. In particular, for this $(M, g)$, we have that
\[
T(H_*(M)) \cong T(H_*(G^u(P))) \hbox{ and } T(H^*(M)) \cong T(H_* (G^s(P)))
\]
where $T(G)$ denotes the torsion subgroup of an abelian group $G$.
\end{theorem}
Note that the cover $g$ obtained in the proof of this theorem is an $(|F|+1)^{{\rm dim}(M)}$-fold cover.

\subsection{The Atiyah--Hirzebruch spectral sequence}
\label{sec:ahss}

In this section, let $X$ denote a finite CW-complex. The Atiyah--Hirzebruch spectral sequence allows one to compute the $K$-theory of $X$ using approximations by its cohomology groups. Specifically, the $E_2$-page of the spectral sequence is given by $E_2^{p,q}=H^p(X;K^q(pt))$ and converges to $K^{p+q}(X)$. The reader can find a similar but more detailed discussion of the Atiyah--Hirzebruch spectral sequence in the context of low dimensional flat manifolds in \cite{Cha:HK}.

It is well known that if $\dim(X)\leq 4$ then all differentials are trivial and one must solve extension problems to compute $K$-theory. Further, if $\dim(X)=5$ and $X$ is an orientable manifold, then again all differentials are trivial. As a brief justification for this, the differentials in the Atiyah--Hirzebruch spectral sequence are pure torsion morphisms (see \cite{bundlebook}), meaning that the image of each differential is a torsion group. If $\dim(X)=5$ then the only possibly nontrivial differential is $d_3:H^2(X)\to H^5(X)$. However, if $X$ is an orientable manifold then $H^5(X)=\Z$ and so we must have $d_3=0$. All higher differentials are trivial due to dimension considerations.

In the case that $X$ is a finite CW-complex with $\dim(X)\leq 5$ and all differentials in the Atiyah--Hirzebruch spectral sequence are trivial, the spectral sequence collapses to give two short exact sequences
\begin{align*}
 0 \to H^4(X;\Z) \to &\widetilde{K}^0(X) \to H^2(X;\Z)\to 0,\\
 0 \to H^5(X;\Z) \to &K^1(X) \to H^3(X;\Z)\oplus H^1(X;\Z)\to 0.
\end{align*}

\section{Invariants of (low dimensional) flat manifolds}

We collect a number of results about the (co)homology, $K$-theory, and $K$-homology of flat manifolds that will be used later in the paper. Many of these results are known, but we feel a summary of them is useful for readers less familiar with flat manifolds.

\subsection{General considerations}
\label{subsec:considerations}

\begin{proposition} \label{Pro:Aflat} Suppose that $A$ is a Bott matrix and $M(A)$ is the associated real Bott manifold. Then,
    \begin{enumerate}[(i)]
    \item (\cite{KM} Lemma 2.1) As a graded ring, $H^*(M(A);\Z_2)$ is generated by degree one elements $x_1,\dots,x_n$ with $n$ relations
\[x_j^2 = x_j\sum_{i=1}^n A_{i,j}x_i \quad \text{for }j=1,\dots, n.\]
    \item (\cite{KM} Lemma 2.2) The real Bott manifold $M(A)$ is orientable if and only if for each row of $A$ the sum of the entries is $0\pmod{2}$.
    \item (\cite{GasLut} Corollary 3.4) The second Betti number $b_2$ is equal to the number of pairs of equal columns of $A$.
\end{enumerate}
\end{proposition}

\begin{lemma} (\cite[Lemma 2.4]{Cha:HK}) \label{lem:Rachel}
    Suppose $M$ is a real Bott manifold with associated matrix $A$. Let r denote the number of columns of A that have all zero entries, and let t denote the number of columns of A that have nonzero entries. Then $H_1(M)\cong \Z^r \oplus \Z_2^t$. 
\end{lemma}

\begin{theorem} \label{thm:realBottFirstBetti}
    If $M$ is a real Bott manifold, then its first Betti number is non-zero.
\end{theorem}
\begin{proof}
    The first column of the matrix $A$ is always a column of zeros. Hence by Lemma \ref{lem:Rachel}, the first Betti number is non-zero.
\end{proof}
\begin{theorem} \label{thm:orientableFourFirstBetti}
    If $M$ is an orientable flat manifold of dimension four, then its first Betti number is non-zero.
\end{theorem}
\begin{proof}
    One can check the list of flat manifolds given by Lambert \cite{Lam:PhD}, but the result also follows from Poincar\'e duality and the fact that the Euler characteristic of a flat manifold is zero. In more detail, we have that
    \[ 0 = 2- 2b_1 + b_2\]
    where $b_1$ is the first Betti number and $b_2$ is the second Betti number. Hence $b_1 \ge 1$ since $b_2\geq 0$.
\end{proof}

The following lemma allows us to compute the $\Z_2$-summands in $H^k(M;\Z)$ for the examples in the following section. First, some notation. Let $\delta$ be the Bockstein map for $0\to \Z\to \Z\to \Z_2 \to 0$ and $\beta$ be the Bockstein map for $0\to \Z_2\to \Z_4\to \Z_2 \to 0$. The associated long exact sequences in cohomology are connected by commutative squares as follows.

\begin{center}
\begin{tikzcd}[column sep=1em, font=\tiny] 
\cdots \arrow[r] & H^{k-1}(M;\Z) \arrow[r, "\times2"]   & H^{k-1}(M;\Z) \arrow[r, "r"] \arrow[d, "\pmod{4}"]   & H^{k-1}(M;\Z_2) \arrow[r, "\delta"] \arrow[d, Rightarrow,no head] & H^{k}(M;\Z) \arrow[r, "\times2"] \arrow[d, "\pmod{2}"] & H^{k}(M;\Z) \arrow[r]   & \cdots \\
\cdots \arrow[r] & H^{k-1}(M;\Z_2) \arrow[r] & H^{k-1}(M;\Z_4) \arrow[r, "r"] & H^{k-1}(M;\Z_2) \arrow[r, "\beta"]                                 & H^{k}(M;\Z_2) \arrow[r, "\times2"]    & H^{k}(M;\Z_4) \arrow[r] & \cdots
\end{tikzcd}
\end{center}

\begin{lemma}
\label{lem:2torsion}
    Let $M$ be a finite CW-complex so that
    \[H^k(M;\Z)\cong\Z^{b_k}\oplus\bigoplus_{p\text{ prime}}\Z_{p^i}^{n_{p^i}}.\]
    Then the set $\set{\beta(x)\st x\in H^{k-1}(M;\Z_2) \text{ and } \beta(x)\neq 0}$ is in bijection with the generators of $\Z_2^{n_2}\subseteq H^k(M;\Z)$, via the map $\beta(x)\mapsto \delta(x)$. 
\end{lemma}
\begin{proof}    
    First, by exactness of the top long exact sequence, for all $x\in H^{k-1}(M;\Z_2)$ we have $2\delta(x)=0$. Now, assuming $\beta(x)\neq 0$, the fact that $\beta(x)=\delta(x)\pmod{2}$ implies both $\delta(x)\neq 0$ and $\delta(x)\in\Z_2^{n_2}$. Thus, $\gen{\delta(x)}\cong\Z_2\subseteq\Z_2^{n_2}$.

    To see that the map is well-defined, suppose that $\beta(x_1)=\beta(x_2)\neq0$, so that $x_1-x_2\in\ker\beta$. Again, $\beta(x_1),\beta(x_2)\neq 0$ implies that $\delta(x_1),\delta(x_2)\in\Z_2^{n_2}$, and so $\delta(x_1-x_2)\in\Z_2^{n_2}$ as well. Since $0=\beta(x_1-x_2)=\delta(x_1-x_2)\pmod{2}$, we must have $\delta(x_1-x_2)=0$ and hence $\delta(x_1)=\delta(x_2)$.
    
    The map is injective, since if $\delta(x_1)=\delta(x_2)$ then $\beta(x_1-x_2)= \delta(x_1-x_2)\pmod{2} =0$. Hence $\beta(x_1)=\beta(x_2)$. For surjectivity, suppose that $\alpha\in H^k(M;\Z)$ such that $\gen{\alpha}=\Z_2 \subseteq\Z_{2}^{n_2}$. Then $2\alpha=0$, so by exactness of the top sequence, there exists some $x\in H^{k-1}(M;\Z_2)$ such that $\alpha=\delta(x)$. In this case, $\beta(x)=\delta(x)\pmod{2}=\alpha\pmod{2}\neq 0$, and so we have a pre-image for $\alpha$.
\end{proof}

\begin{remark}
\label{rem:2torsion}
   For a real Bott manifold $M$, this lemma allows us to compute the 2-torsion in $H^*(M;\Z)$, which we will show in detail in Example \ref{ex:5Dnot}. This relies on Proposition \ref{Pro:Aflat} item (1), which allows us to compute the ring structure of $H^*(M;\Z_2)$ using the Bott matrix that defines $M$. We will also need the following facts about the Bockstein map:
\begin{enumerate}[(i)]
    \item for $x\in H^1(M;\Z_2)$, $\beta(x)=x^2$; and
    \item $\beta$ is a derivation, i.e., $\beta(xy) = \beta(x)y+(-1)^{|x|}x\beta(y) = \beta(x)y+x\beta(y)\pmod{2}$;
    \item thus, for $x,y\in H^1(M;\Z_2)$ we have $\beta(xy)=x^2y+xy^2$.
\end{enumerate}

\end{remark}

\subsection{Some specific examples}
\label{subsec:examples}
We discuss a number of explicit examples of flat manifolds. The reader can skip this section and only refer back when the examples are used in the later sections. We use the notation in \cite{Lam:PhD} when referencing flat manifolds of low dimension.

\begin{example}
We consider $O^3_6$ from Lambert's list \cite{Lam:PhD}. This manifold is the (three dimensional) Hantzsche--Wendt manifold. It has the following homology:
\[
H_*(O^3_6) \cong
\begin{cases} \Z & *=0 \hbox{ or }3, \\
\Z_4 \times \Z_4 & *=1, \\
\{ 0 \} & \hbox{otherwise.}
\end{cases}
\]
In particular, it is worth noting that this is the only flat manifold of dimension three with first Betti number zero. 
\end{example}

\begin{example} \label{ex:O49}
    In this example we consider $O^4_9$ in the notation of Lambert's thesis \cite{Lam:PhD}. The (co)homology can be computed using the fact the manifold is four dimensional, orientable, and has $H_1$-group $\Z \oplus \Z_2^3$:
    \begin{align*}
    H_* (O_{9}^4) &\cong \begin{cases}
        \Z & *=0, 3, 4\\
        \Z \oplus \Z_2^3 & *=1,\\
        \Z_2^3 & *=2,\\
        \{0\} & \text{otherwise,}
    \end{cases} & H^*(O_{9}^4) &\cong \begin{cases}
    \Z & *=0, 1, 4,\\
    \Z\oplus \Z_2^3 & *=3,\\
    \Z_2^3 & *=2,\\
    \{0\} & \text{otherwise.}
    \end{cases}
\end{align*}
It follows from the Atiyah--Hirzebruch spectral sequence, see for example \cite{Ros:4Dmfld}, 
that the $K$-theory of $O^4_9$ is as follows:
\[ K^0(O^4_9) \cong \Z^2 \oplus \Z_2^3 \hbox{ and } K^1(O^4_9)\cong \Z^2\oplus \Z_2^3.\]
\end{example}

\begin{example} \label{ex:Rachel}
    The flat manifold used in the construction of the counterexample to the HK-conjecture in \cite{Cha:HK} is $N^4_{31}$ in Lambert's notation \cite{Lam:PhD}. It is the real Bott manifold given by the matrix
    \[ \left[ \begin{array}{cccc}
    0 & 1 & 0 & 0  \\
    0 & 0 & 1 & 0  \\
    0 & 0 & 0 & 1  \\
    0 & 0 & 0 & 0  \\
    \end{array} \right]. \]

We calculate the (co)homology groups by combining Proposition \ref{Pro:Aflat} item (3) and Lemma \ref{lem:Rachel}, and list the results below. Of note, a computation of the second Betti number was omitted from \cite{Cha:HK}, so we present the complete calculation of the (co)homology groups.
\begin{align*}
    H_* (N_{31}^4) &\cong \begin{cases}
        \Z & *=0,\\
        \Z \oplus \Z_2^3 & *=1,\\
        \Z_2^3 & *=2,\\
        \Z_2 & *=3,\\
        \{0\} & \text{otherwise,}
    \end{cases} & H^*(N_{31}^4) &\cong \begin{cases}
    \Z & *=0,1,\\
    \Z_2^3 & *=2,3,\\
    \Z_2 & *=4,\\
    \{0\} & \text{otherwise.}
    \end{cases}
\end{align*}

It is shown in Example 5.3 of \cite{Cha:HK} that this manifold has an extension issue in the Atiyah--Hirzebruch spectral sequence. Combining this with the (co)homology calculations above gives
\begin{align*}
    K^*(N_{31}^4) &\cong \begin{cases}
        \Z \oplus \Z_2^2 \oplus \Z_4 & *=0,\\
        \Z \oplus \Z_2^3 & *=1,
    \end{cases}
    &
    K_*(N_{31}^4) &\cong \begin{cases}
        \Z \oplus \Z_2^3 & *=0,\\
        \Z \oplus \Z_2^2 \oplus \Z_4 & *=1.
    \end{cases}
\end{align*}

\end{example}

\begin{example} \label{ex:5Dnot}
    Let $M$ be the real Bott manifold associated with the matrix
    \[ \left[ \begin{array}{ccccc}
    0 & 1 & 0 & 1 & 0 \\
    0 & 0 & 1 & 0 & 1 \\
    0 & 0 & 0 & 1 & 1 \\
    0 & 0 & 0 & 0 & 0 \\
    0 & 0 & 0 & 0 & 0
    \end{array} \right]. \]
    In Section \ref{sec:HKcou} we will show that this flat manifold leads to a counterexample to the HK-conjecture. The manifold is orientable, but does not admit a ${\rm spin^c}$-structure by \cite[Example 2]{GalSzc}.

    Here we give a detailed calculation of the cohomology groups to display the required techniques. First, by Proposition \ref{Pro:Aflat} item (3) and Lemma \ref{lem:Rachel}, the second Betti number is zero, and $H_1(M)\cong\Z\oplus\Z_2^4$. Using the UCT and the fact that $M$ is orientable, we have $H^0(M)\cong H^1(M) \cong H^5(M)\cong \Z$ and $H^2(M)\cong \Z_2^4$. By Poincar\'e duality, we get that $H^4(M)\cong\Z\oplus\Z_2^4$. So we only need to compute $H^3(M)$. We will use Lemma \ref{lem:2torsion} and Remark \ref{rem:2torsion}. Using Proposition \ref{Pro:Aflat} item (1), $H^*(M;\Z_2)$ is generated by degree 1 elements $x_1,x_2,x_3,x_4,x_5$, that satisfy the relations
    \[x_1^2 = 0,\quad x_2^2 = x_2x_1,\quad x_3^2 = x_3x_2,\quad x_4^2 = x_4(x_1+x_3),\quad x_5^2 = x_5(x_2+x_3). \]
    Now, we compute
    \begin{align*}
        \beta(x_1x_2) &= x_1^2x_2+x_1x_2^2 = 0, \\
        \beta(x_1x_3) &= x_1^2x_3+x_1x_3^2 = x_1x_2x_3, \\
        \beta(x_1x_4) &= x_1^2x_4+x_1x_4^2 = x_1x_3x_4,\\
        \beta(x_1x_5) &= x_1^2x_5+x_1x_5^2 = x_1x_3x_5+x_1x_2x_5, \\
        \beta(x_2x_3) &= x_2^2x_3+x_2x_3^2 = 2x_1x_2x_3=0, \\
        \beta(x_2x_4) &= x_2^2x_4+x_2x_4^2 = x_2x_3x_4, \\
        \beta(x_2x_5) &= x_2^2x_5+x_2x_5^2 = x_2x_3x_5, \\
        \beta(x_3x_4) &= x_3^2x_4+x_3x_4^2 = x_1x_3x_4 &&\text{duplicate of $\beta(x_1x_4)$,} \\
        \beta(x_3x_5) &= x_3^2x_5+x_3x_5^2 = x_2x_3x_5 &&\text{duplicate of $\beta(x_2x_5)$,}  \\
        \beta(x_4x_5) &= x_4^2x_5+x_4x_5^2 = x_1x_4x_5+x_2x_4x_5.
    \end{align*}
    Since there are six distinct nonzero outputs, Lemma \ref{lem:2torsion} gives that $H^3(M;\Z) = \Z^{b_3}\oplus \Z_2^6\oplus T$, where $T$ is a (potentially trivial) torsion group consisting of $2^n$-torsion for $n>1$. To compute $b_3$ and $T$, we analyze the long exact sequence in cohomology induced by the coefficient sequence $0\to \Z \xrightarrow{\times 2} \Z \xrightarrow{r} \Z_2\to 0$.
    Inserting the known groups, this long exact sequence is
    \[
    \dots \to \Z_2^4 \xrightarrow{r} \Z_2^{10}\xrightarrow[(*)]{\beta} \Z^{b_3}\oplus \Z_2^6\oplus T\xrightarrow{\times 2} \Z^{b_3}\oplus \Z_2^6\oplus T \xrightarrow{r}\Z_2^{10}\xrightarrow[(**)]{\beta}\Z\oplus\Z_2^4 \xrightarrow{\times 2}\cdots,
    \]
    where we have used the fact that for a real Bott manifold of dimension $d$, $H^k(M;\Z_2)\cong \Z_2^{\binom{d}{k}}$. Analyzing the sequence at the arrow marked $(*)$, we have that $\ker\beta = \im(r) = \Z_2^4$ and $\im\beta = \ker(\times 2) = \Z_2^{6+|T|}$. By Rank-Nullity in $\Z_2$, we must have $|T|=0$. A similar analysis at the arrow marked $(**)$ reveals that $b_3=0$, and hence $H^3(M;\Z)\cong\Z_2^6$.
    
 In summary, the (co)homology groups for this manifold are given by
\begin{align*}
    H_*(M) &\cong \begin{cases}
        \Z & *=0,4,5,\\
        \Z \oplus \Z_2^4 & *=1,\\
        \Z_2^6 & *=2,\\
        \Z_2^4 & *=3,\\
        \{0\} & \text{otherwise,}
    \end{cases}
    &
    H^*(M) &\cong \begin{cases}
        \Z & *=0,1,5,\\
        \Z_2^4 & *=2,\\
        \Z_2^6 & *=3,\\
        \Z \oplus \Z_2^4 & *=4,\\
        \{0\} & \text{otherwise.}
    \end{cases}
\end{align*}


\end{example}

\begin{example} \label{ex:5Dyes}
    Next, we consider the real Bott manifold associated with the matrix
    \[ \left[ \begin{array}{ccccc}
    0 & 0 & 1 & 0 & 1 \\
    0 & 0 & 1 & 1 & 0 \\
    0 & 0 & 0 & 1 & 1 \\
    0 & 0 & 0 & 0 & 0 \\
    0 & 0 & 0 & 0 & 0
    \end{array} \right] \]
    Again, in Section \ref{sec:HKcou}, we will show that this manifold leads to a counterexample to the HK-conjecture. It is orientable, admits a ${\rm spin^c}$-structure, but does not admit a spin-structure \cite{GalSzc}. 

    While we omit the details, the (co)homology groups for this manifold can be computed using the techniques demonstrated in the previous example. The (co)homology groups are
\begin{align*}
    H_*(M) &\cong \begin{cases}
        \Z & *=0,5,\\
        \Z^2 \oplus \Z_2^3 & *=1,\\
        \Z \oplus \Z_2^6 & *=2,\\
        \Z \oplus \Z_2^3 & *=3,\\
        \Z^2 & *=4,\\
        \{0\} & \text{otherwise,}
    \end{cases}
    &
    H^*(M) &\cong \begin{cases}
        \Z & *=0,5,\\
        \Z^2 & *=1,\\
        \Z \oplus \Z_2^3 & *=2,\\
        \Z \oplus \Z_2^6 & *=3,\\
        \Z^2 \oplus \Z_2^3 & *=4,\\
        \{0\} & \text{otherwise.}
    \end{cases}
\end{align*}
\end{example}

\section{Minimal dynamical systems}

\subsection{Existence of locally free circle actions on flat manifolds}
The goal of this section is a particular answer to the existence of minimal homeomorphisms in the case of flat manifolds. The key tool is a theorem of Fathi and Herman. 

Let $S^1$ be the unit circle in $\C$. We recall that an $S^1$-action on $M$ is {\it free} if for each $x\in M$, 
\[ \{ g \in S^1 \mid gx=x \} = \{ 1 \}.\]
It is {\it locally free} if for each $x\in M$, $\{ g \in S^1 \mid gx=x \}$ is a finite set. 

\begin{theorem}(Fathi--Herman \cite{FatHer:Diffeo}) \label{thm:FatHer}
    Suppose that $M$ is a closed manifold that admits a smooth locally free $S^1$-action. Then $M$ admits a minimal diffeomorphism that is homotopic to the identity. 
\end{theorem}
Next, we apply this result of Fathi and Herman in the case of flat manifolds.
\begin{theorem} \label{thm:circleActionFirstBetti}
    Suppose that $M$ is a flat manifold. Then $M$ admits a smooth locally free $S^1$-action if and only if the first Betti number of $M$ is non-zero. In particular, if $M$ is a flat manifold with non-zero first Betti number, then it admits a minimal diffeomorphism that is homotopic to the identity.
\end{theorem}

\begin{remark} \label{rem:CirAct}
    In \cite{CR}, Conner and Raymond showed that for an effective $S^1$-action on a closed aspherical manifold $M$, the orbit map for any point induces an embedding of $\mathbb{Z}$ into the center of $\pi_1(M)$. They conjectured the converse, now called the Conner--Raymond conjecture: for a closed aspherical manifold $M$, if $\pi_1(M)$ has a nontrivial center then $M$ admits an effective and smooth $S^1$-action. This was shown to be false in general in \cite{CWY}. Theorem 4.2 can be read as the Conner--Raymond conjecture for flat manifolds.

    The first part of Theorem \ref{thm:circleActionFirstBetti} is certainly known by experts in the field of group actions on manifolds. However, it is probably unfamiliar to researchers in operator algebras. Furthermore, there is an unfortunate error in \cite[Theorem 5.2]{CR}. Although this error is corrected in \cite{ConMon}, it might cause some confusion. As such, we include a short, self-contained proof that should be accessible to a reader familiar with basic flat manifold theory \cite{Cha:flat}.
\end{remark}
\begin{proof}
    Let $G \leq O(n)\ltimes\R^n$ be a Bieberbach group acting on $\R^n$, with $L=\{v \in \R^n \mid (I,v) \in G\} \leq G$ its lattice and $F=G/L$ its holonomy group. Recall that in Section \ref{sec:flat} we noted that $L\cong \Z^n$. 
    
    For any $(A,w) \in G$ and $v \in L$ we have 
    $$(A,w)\cdot (I,v) \cdot (A,w)^{-1}=(I,Av),$$
    which is dependent only on $A$. In this way the holonomy group $F$ acts on the lattice of $G$. Let $N=\{v \in L\mid Fv=v\}$ be the fixed point subspace of $L$. By definition, $N$ is isomorphic to the center $Z(G)$ and by Corollary 1.3 in \cite{HS} we know that the rank of $N$ is equal to the rank of the abelianization of $G$.
    \par Suppose we have a nonzero vector $v \in N$. Define an $\R$-action $\varphi_t$ on $\R^n$ by $\varphi_t(x)=x+tv$. Since $(I,v)$ is central in $G$ then $\varphi_t$ commutes with the action of $G$ on $\R^n$ and thus descends to a smooth action on the quotient flat manifold $M = \R^n/G$. Since the orbits of $G$ are discrete sets, then for a fixed $x\in \R^n$ we have $\varphi_t(x)=Ax+w$ for some $(A,w)\in G$ and for $t$ in the discrete subgroup $\Z\subseteq \R$. Thus, the resulting action of $\R$ on $M$ descends to a locally free $S^1$-action.
\end{proof}

\begin{corollary}
    Each real Bott manifold admits a minimal diffeomorphism that is homotopic to the identity.
\end{corollary}
\begin{proof}
    The proof follows from Theorem \ref{thm:realBottFirstBetti} and Theorem \ref{thm:circleActionFirstBetti}.
\end{proof}
\begin{remark}
    The interested reader can find far more about $S^1$ and, more generally, toral actions on real Bott manifolds in \cite{KamYosNaz}.
\end{remark}

\begin{corollary}
    Each orientable flat manifold of dimension four admits a minimal diffeomorphism that is homotopic to the identity.
\end{corollary}

\begin{proof}
    The proof follows from Theorem \ref{thm:orientableFourFirstBetti} and Theorem \ref{thm:circleActionFirstBetti}.
\end{proof}

\begin{corollary}
    Nine of the ten flat manifolds of dimension three admit a minimal diffeomorphism that is homotopic to the identity.
\end{corollary}
\begin{proof}
    The proof follows from Theorem \ref{thm:orientableFourFirstBetti} and the fact that the first Betti numbers of such manifolds is known, see for example Lambert \cite{Lam:PhD}.
\end{proof}

\begin{question}
    Does the three dimensional Hantzsche--Wendt manifold (which is the only flat manifold of dimension three with first Betti number zero) admit a minimal homeomorphism (or diffeomorphism)?
\end{question}
The same question can be asked of any flat manifold with first Betti number zero. However, we believe it is worth isolating the Hantzsche--Wendt manifold because it seems to the authors to be the most basic closed manifold where the question of whether it admits a minimal homeomorphism is open.

\begin{corollary}
    70 of the 74 flat manifolds of dimensional four admit a minimal diffeomorphism that is homotopic to the identity. Using the notation of Lambert \cite{Lam:PhD}, the exceptions are $N^4_{44}$, $N^4_{45}$, $N^4_{46}$, and $N^4_{47}$; for these manifolds it is an open problem whether they admit a minimal homeomorphism.
\end{corollary}
\begin{proof}
    The proof follows from Theorem \ref{thm:orientableFourFirstBetti} and the fact that the first Betti numbers of such manifolds is known, see for example Lambert \cite{Lam:PhD}.
\end{proof}

\subsection{Examples and trace spaces}
Using the results in the previous section, we study the crossed product algebras obtained from a minimal homeomorphism on a flat manifold. 

\begin{example} \label{ex:flaHomId}
    Let $M$ be a flat manifold with non-zero first Betti number and $\varphi: M \rightarrow M$ be a minimal diffeomorphism that is homotopic to the identity, which exists by Theorem \ref{thm:circleActionFirstBetti}.
    
        Then, since the $\phi$ is homotopic to the identity (see for example \cite{Bla:k-theory}) we have
    \[ K_0(C(M) \rtimes_{\varphi}\Z) \cong K_1(C(M)\rtimes_{\varphi}\Z)\cong K^0(M) \oplus K^1(M).\]
The C$^*$-algebra $C(M) \rtimes_{\varphi}\Z$ is simple, separable, unital, nuclear, satisfies the UCT, and because $M$ is finite dimensional it fits within the classification program. By picking $M$ with ``interesting" $K$-theory one gets classifiable crossed product with ``interesting" $K$-theory. 
    
    As an explicit example, take $M$ to be $O^4_9$ from Lambert's thesis \cite{Lam:PhD}. Then, using Example \ref{ex:O49}, we get
    \[ K^0(M) \cong K^1(M)\cong \Z^2\oplus \Z_2^3, \]
    and hence, 
    \[  K_*(C(M) \rtimes_{\varphi} \Z) \cong \Z^4 \oplus \Z_2^6.\]
    Many other examples fit within this framework. Examples with torsion of order three can be obtained using $O^3_4$ and order four using $N^3_4$ (again using the notation from \cite{Lam:PhD}). 
\end{example}

\begin{example} \label{ex:FlaNotHomId}
    Given a flat manifold $M$, we can form $S^1\times M$. This manifold is also flat and admits a free $S^1$-action where $\lambda \in S^1$ acts via $\lambda \cdot (z, m)=(\lambda z, m)$. Next, take $\alpha: M \rightarrow M$ a finite order diffeomorphism. Then by \cite[Theorem 4.1 and Example 4.2]{DPS:min}, there exists a minimal diffeomorphism on $S^1\times M$ whose induced map on cohomology and $K$-theory is given by $\text{id} \times \alpha_*$ where $\alpha_*$ denotes the relevant induced map (in cohomology or $K$-theory). 

    As a class of subexamples of this more general framework, one can take $M$ where $M$ is the orientable double cover of a nonorientable flat manifold. Then, basic covering space theory implies that $M$ admits an order two diffeomorphism that we can use as our $\alpha$. Explicit examples in low dimension can be found in \cite{Lam:PhD} Specifically, see page 23 and pages 26-29 where the last column of the chart gives the orientable double cover.

    It is worth noting that for these subexamples the $\Z_2$-action obtained from the double cover is a free action. However, for the general framework (see \cite[Theorem 4.1 and Example 4.2]{DPS:min}), there is no assumption that the action obtained from $\alpha$ needs to be free. As such, there are many other examples since there are many $\alpha: M \rightarrow M$ that are involutions, but do not induce free $\Z_2$-actions. A simple example is complex conjugation on $M=S^1$ where we view $S^1$ as the unit circle in the complex plane.
\end{example}

The next theorem follows from the main result of \cite{BCR:min}.
\begin{theorem} \label{thm:minTraces}
    Suppose that $M$ is a closed manifold with dimension greater than or equal to two and $\varphi: M \rightarrow M$ is a minimal, uniquely ergodic diffeomorphism, and let $T$ be a Choquet simplex. Then there exists $\widetilde{\varphi}: M \rightarrow M$ a minimal homeomorphism such that 
    \begin{enumerate}
        \item $K_*(C(M) \rtimes_{\varphi} \Z) \cong K_*(C(M) \rtimes_{\widetilde{\varphi}} \Z)$ and
        \item $T(C(M) \rtimes_{\widetilde{\varphi}} \Z)\cong T$
    \end{enumerate}
\end{theorem}
\begin{proof}
    The main result of \cite{BCR:min} implies that there exists $\widetilde{\varphi}$ with $T$ as its simplex of invariant measures. Furthermore, see \cite[Section 1.5]{BCR:min}, $\widetilde{\varphi}$ is the limit of a sequence of homeomorphisms $f_n=\Phi_n^{-1} \circ \varphi \circ \Phi_n$ where for each $n$, $\Phi_n: M \rightarrow M$ is a homeomorphism. Since the homeomorphism group of a closed manifold is locally contractible, there exists $N\in \N$ such that $\widetilde{\varphi}$ is homotopic to $f_N=\Phi_N^{-1} \circ \varphi \circ \Phi_N$. Since the $K$-theory of the crossed product is a homotopy invariant, we have that 
    \[
    K_*(C(M) \rtimes_{\varphi} \Z) \cong K_*(C(M) \rtimes_{f_N} \Z) \cong K_*(C(M) \rtimes_{\widetilde{\varphi}} \Z).
    \]
    Finally, the simplex of invariant measures is the same as the simplex of traces on the crossed product. 
\end{proof}

\begin{remark}
    The previous theorem, in particular, can be applied to the constructions in Examples \ref{ex:flaHomId} and \ref{ex:FlaNotHomId}. It is important to note that the previous theorem produces a homeomorphism, not a diffeomorphism, see \cite[Introduction]{BCR:min} for more. 
\end{remark}

\section{Locally expanding self-covers}

In this section, we consider locally expanding self-covers of flat manifolds and the associated $C^*$-algebras. There are two main results. 

For the first, we construct principal counterexamples to the HK-conjecture building on \cite{Dee:HK, Cha:HK}. We also compute the groupoid homology and the $K$-theory for the counterexample given in \cite{Cha:HK}; in \cite{Cha:HK}, it was shown that they do not agree, but they were not explicitly computed. 

For the second result, we show that $S\otimes D \cong U\otimes D$ where $S$ is the stable algebra associated to the locally expanding self-cover, $U$ is the unstable algebra associated to the locally expanding self-cover, and $D$ is the universal UHF-algebra. The second listed author is currently writing up a proof that this holds for any Smale space. Thus, we have verified this result in the special case when the Smale space is obtained from a locally expanding self-cover. We also give a few examples where $S\not\cong U$. 

\subsection{Principal counterexamples to the HK-conjecture}
\label{sec:HKcou}
\begin{lemma} (Generalization of \cite[Lemma 5.1]{Cha:HK})
\label{lem:Rachel5D}
    Suppose that $M$ is a connected manifold of dimension at most five with $H^2(M)\cong \Z^{b_2}\oplus \Z_2^{t_2}$ and $H^4(M) \cong \Z^{b_4} \oplus \Z_2^{t_4}$ for some $t_2, t_4 >0$. If there exists $x\in H^1(M;\Z_2)$ such that $x^4\neq 0$, then $T(K^0(M)) \not\cong T( \oplus_{i} H^{2i}(M))$. 
\end{lemma}
\begin{proof}
    As discussed in Section \ref{sec:ahss}, for an orientable manifold of dimension at most 5, all of the differentials in the Atiyah--Hirzebruch spectral sequence are trivial. With our assumptions on the cohomology groups, the spectral sequence gives a short exact sequence of the form
    \[0\to \Z^{b_4}\oplus\Z_2^{t_4}\to \widetilde{K}^0(M)\to \Z^{b_2}\oplus\Z_2^{t_2} \to 0. \]
    Let $\xi$ be the real line bundle over $M$ whose first Stiefel--Whitney class is $x$, i.e., $w_1(\xi)=x$, and let $c\xi$ denote its complexification (obtained by tensoring each fiber with $\C$). By the same argument as in the proof of Lemma 5.1 in \cite{Cha:HK}, we have $c_1(c\xi)\in\Z_2^{t_2}$. Theorem 3 in \cite{Ros:4Dmfld} implies that $c\xi-1\in \widetilde{K}^0(M)$ is a lift of $c_1(c\xi)$ along the surjection in the above short exact sequence. There are two cases. If $c\xi-1$ is a torsion element in $K$-theory then, as in the proof of Lemma 5.1 in \cite{Cha:HK}, the assumption that $x^4\neq 0$ implies that $\Z_4\leq \widetilde{K}^0(M)$. On the other hand, we could have that $c\xi-1$ is not a torsion element. In this case, $\widetilde{K}^0(M)$ has at least one fewer copy of $\Z_2$ than $\bigoplus_{i} H^{2i}(M)$. In either case, the result follows.
\end{proof}

\begin{remark}
    The assumptions on the cohomology groups in the previous lemma are somewhat mysterious. Two situations where they are satisfied will hopefully help clarify them. 
    
    The first situation is when $M$ is four dimensional and nonorientable. Then $H^4(M) \cong \Z_2$, so one of the assumptions is automatic. The assumption on $H^2(M)$ is natural when considering real Bott manifolds since for such manifolds $H_1(M) \cong \Z^{b_1} \oplus \Z_2^{t_1}$ for some $b_1\geq 1$ and $t_1\geq 0$. The UCT implies that $H^2(M) \cong \Z^{b_2} \oplus \Z_2^{t_1}$.

    The second situation is when $M$ is a five dimensional orientable real Bott manifold. Then the assumption on $H^2(M)$ holds for the same reason as in the previous paragraph. Moreover, the assumption on $H^4(M)$ holds by Poincar\'e duality and our knowledge of $H_1(M)$.
\end{remark}

\begin{theorem} \label{thm:Rac} (\cite[Theorem 5.2]{Cha:HK})
Suppose that $Y$ is a flat manifold with $T(K^*(Y))\not\cong T\left(\bigoplus_i H^{2i+*}(Y)\right)$. Then there exists a locally expanding self-cover $g:Y\to Y$ such that the corresponding odometer $\G$ is a counterexample to the HK-conjecture. Moreover, the relevant groupoid is principal.
\end{theorem}

Finally, we show that Lemma \ref{lem:Rachel5D} can be applied to a number of real Bott manifolds. Then, based on Theorem \ref{thm:Rac}, we obtain principal counterexamples to the HK-conjecture. As mentioned, this builds on the ones constructed in \cite{Dee:HK, Cha:HK}.

\begin{example}
    In \cite{Cha:HK}, it was shown that Lemma \ref{lem:Rachel5D} holds for the four dimensional real Bott manifold in Example \ref{ex:Rachel}. This was used in \cite{Cha:HK} to produce a low dimensional principal counterexample to the HK-conjecture.  

    We can say more about this example. Namely, we compute the $K$-theory and groupoid homology for a particular choice of self-cover (which leads to a counterexample to the HK-conjecture). Let $M$ denote the manifold, which is $N^4_{31}$ in the notation of Lambert's thesis \cite{Lam:PhD}. One cover satisfying Theorem \ref{mainResultTorsion} is the $9^4$-fold cover that is obtained from the cover of $S^1\times S^1\times S^1\times S^1$ that is the product of four copies of the nine fold cover of $S^1$. We note that for this example $|F|=8$ and $d=4$. We denote this cover by $g: M \rightarrow M$

    It follows from \cite{Dee:REU} that $H_0(G^u(P))\cong \Z[1/3]$. By Example \ref{ex:Rachel}, $H_1(M) \cong \Z \oplus \Z_2^3$. The specific nature of the cover implies that $g_*$ acts by multiplication by nine on each of the factors, so that the transfer map acts by multiplication by $9^3$ on each factors. Theorem \ref{thm:KandHcompFlat} then implies that $H_1(G^u(P)) \cong \Z[1/3]\oplus \Z_2^3$. The other non-trivial homology groups are pure torsion. It follows from Theorem \ref{mainResultTorsion} and Example \ref{ex:Rachel} that $H_2(G^u(P)) \cong \Z_2^3$ and $H_3(G^u(P))\cong \Z_2$. In a similar way, one can compute the groupoid homology of $G^s(P)$. We omit the details.
    
    In summary, we have that
    \begin{align*}
    H_* (G^u(P)) &\cong \begin{cases}
        \Z[1/3] & *=0,\\
        \Z[1/3] \oplus \Z_2^3 & *=1,\\
        \Z_2^3 & *=2,\\
        \Z_2 & *=3,\\
        \{0\} & \text{otherwise,}
    \end{cases} & H_*(G^s(P)) &\cong \begin{cases}
    \Z[1/3] & *=0,1,\\
    \Z_2^3 & *=2,3,\\
    \Z_2 & *=4,\\
    \{0\} & \text{otherwise.}
    \end{cases}
\end{align*}

Next, we consider the $K$-theory of the $C^*$-algebras. Based on Theorem \ref{thm:KandHcompFlat}, we must compute the transfer map on the $K$-theory of $M$ (recall that $M=N^4_{31}$ in Lambert's notation, see Example \ref{ex:Rachel}). First, we have that $K^0(M) \cong \Z \oplus \widetilde{K}_0(M)$ where $\widetilde{K}_0(M)$ denotes the reduced $K_0$-group. On the $\Z$ factor the transfer map on $K$-theory acts as multiplication by the fold of the cover (it is $9^4$ in this case) see \cite[Theorem 9.3]{DeeYas:WieSol} for details. 

Next, since the relevant manifold is four dimensional, the Atiyah–Hirzebruch spectral sequence reduces to the following two short exact sequences:
\begin{align*}
   0 \rightarrow H^4(M) \rightarrow & \widetilde{K}^0(M) \rightarrow H^2(M) \rightarrow 0 \\
   0 \rightarrow H^3(M) \rightarrow & K^1(M) \rightarrow H^1(M) \rightarrow 0, 
\end{align*}
where it is worth noting that the second sequence splits (because $H^1(M)$ finitely generated and torsion-free).

Based on the computations in Example \ref{ex:Rachel}, these short exact sequences become
\begin{align*}
   0 \rightarrow \Z_2 \rightarrow & \Z_2^2\oplus \Z_4 \rightarrow \Z_2^3 \rightarrow 0 \\
   0 \rightarrow \Z_2^3 \rightarrow & \Z\oplus \Z_2^3 \rightarrow \Z \rightarrow 0. 
\end{align*}
Since $g$ is a self-cover of a flat manifold, there is no Todd class correction term relating the transfer map in $K$-theory to the transfer map in cohomology. Therefore, we get commutative diagrams
\begin{center}
\begin{tikzcd}[column sep=1em]
0 \arrow[r] & \Z_2 \arrow[r] \arrow[d, "g!"]  & \Z_2^2\oplus \Z_4 \arrow[r] \arrow[d, "g_K!"]   & \Z_2^3 \arrow[r] \arrow[d, "g!"] & 0 \\
0 \arrow[r] & \Z_2 \arrow[r] & \Z_2^2\oplus \Z_4 \arrow[r] & \Z_2^3  \arrow[r] & 0
\end{tikzcd}
\end{center}
and
\begin{center}
\begin{tikzcd}[column sep=1em]
0 \arrow[r] & \Z_2^3 \arrow[r] \arrow[d, "g!"]  & \Z \oplus \Z_2^3 \arrow[r] \arrow[d, "g_K!"]   & \Z \arrow[r] \arrow[d, "g!"] & 0 \\
0 \arrow[r] & \Z_2^3 \arrow[r] & \Z \oplus \Z_2^3 \arrow[r] & \Z \arrow[r] & 0
\end{tikzcd}
\end{center}
where $g!$ denotes the transfer on cohomology and $g_K!$ denotes the transfer on $K$-theory. By Theorem \ref{mainResultTorsion} our choice of $g$, $g!$ are isomorphisms on torsion. Hence, by the Five Lemma, $g_K!$ is also an isomorphism in the first short exact sequence. 

In the second short exact sequence, the first vertical map is the identity and the third is given by multiplication by a power of three. Taking inductive limits, we get a short exact sequence
\[
0 \rightarrow \Z_2^3 \rightarrow K_1(C^*_r(G^s(P))) \rightarrow \Z[1/3] \rightarrow 0.
\]
Finally, ${\rm Ext}^1(\Z[1/3], \Z_2^3)$ is trivial, so this sequence splits. A similar argument computes the $K$-theory of the unstable algebra. A summary is as follows:
\begin{align*}
    K_*(C^*_r(G^s(P))) &\cong \begin{cases}
        \Z[1/3] \oplus \Z_2^2 \oplus \Z_4 & *=0,\\
        \Z[1/3] \oplus \Z_2^3 & *=1.
    \end{cases}
    \\
    K_*(C^*_r(G^u(P))) &\cong \begin{cases}
        \Z[1/3] \oplus \Z_2^3 & *=0,\\
        \Z[1/3] \oplus \Z_2^2 \oplus \Z_4 & *=1.
    \end{cases}
\end{align*}

\end{example}

\begin{example}
    Next, we consider the five dimensional real Bott manifolds discussed in Examples \ref{ex:5Dnot} and \ref{ex:5Dyes}. We will show that Lemma \ref{lem:Rachel5D} and therefore Theorem \ref{thm:Rac} apply to both.

    First, we consider the real Bott manifold from Example \ref{ex:5Dnot}. Let $x_1, \ldots, x_5$ be the generators of $H^1(M;\Z_2)$. Then, using Proposition \ref{Pro:Aflat} Part (1), we have the following relations:
    \[
x_1^2=0, \ x_2^2=x_2x_1, \ x_3^2=x_3x_2, \ x_4^2=x_4x_3+x_4x_1,  \ x_5^2=x_5x_3+x_5x_2.
    \]
    Using these relations, 
    \begin{align*}
        x_5^4 & = (x_5x_3+x_5x_2)^2 \\
        & = x_5^2x_3^2+x_5^2x_2^2 \\
        & = (x_5x_3+x_5x_2)x_3^2+(x_5x_3+x_5x_2)x_2^2 \\
        & = x_5x_3^3+x_5x_3^2x_2+x_5x_3x_2^2 +x_5 x_2^3 \\
        & = x_5x_3x_2x_1 \neq 0
    \end{align*}
Hence, the hypotheses of Lemma \ref{lem:Rachel5D} holds for this real Bott manifold.

    The calculation for the real Bott manifold considered in Example \ref{ex:5Dyes} is similar. In this case, one shows that $x_4^4 \neq 0$. The details are omitted. 
\end{example}

\begin{theorem} \label{thm:NotHKgood}
    For each $d\ge 5$, there exists a $d$-dimensional orientable real Bott manifold and locally expanding self-cover such that the associated odometer groupoid and the unstable groupoid are each principal counterexamples to the HK-conjecture. In addition, the stable algebra associated to this system is not HK-good.
\end{theorem}

\begin{proof}
    We begin by noting that all the relevant groupoids are principal.

    For the odometer groupoid, the previous example gives the result for $d=5$. Then, in the same way as \cite[Theorem 5.4]{Cha:HK}, we obtain higher dimensional examples by crossing with copies of the circle.
    
    The unstable groupoid is Morita equivalent to the odometer groupoid (see Theorem \ref{thm:KandHcompFlat} or \cite{Nek:SelfSmale}). Since both groupoid homology and $K$-theory are Morita invariants, the unstable groupoid also is a counterexample to the HK-conjecture. 
    
    For the stable groupoid, the groupoid homology and $K$-theory computations are similar (again, using the previous example).
\end{proof}

\subsection{Smale space C$^*$-algebras}
In this section we study the structure of the stable and unstable $C^*$-algebras associated to the solenoid obtained from an expanding self-cover of a flat manifold.
\begin{theorem} 
    Suppose that $M$ is flat manifold and $g: M \rightarrow M$ is a locally expanding self-cover. In particular, $g$ is an $n$-fold cover for some $n>1$. Also let $S$ and $U$ be the stable and unstable $C^*$-algebras associated to the Smale space obtained from the solenoid associated to $(M, g)$. Then 
\begin{enumerate}
    \item $K_0(S) \cong \Z[1/n] \oplus G_1$ for some abelian group $G_1$ and 
    \[ K^+_0(S)= \{ (a, b) \in \Z[1/n] \oplus G_1 \mid a>0\}\cup \{ (0,0) \}, \]
    \item $K_0(U) \cong \Z[1/n] \oplus G_2$ for some abelian group $G_2$ and 
    \[ K^+_0(U)= \{ (a, b) \in \Z[1/n] \oplus G_2 \mid a>0\}\cup \{ (0,0) \}. \]
\end{enumerate}
\end{theorem}
\begin{proof}
We begin with statements about $S$. Theorem \ref{thm:KandHcompFlat} implies that
\[  K_*(S) \cong \varinjlim ( K^*(M), t_{{\rm K-theory}}),
\]
where $t_{{\rm K-theory}}$ is the transfer map on $K$-theory associated to the covering map $g$. 

Since $M$ is connected, $K^*(M)\cong H^0(M) \oplus G$ for some abelian group $G$ where $H^0(M) \cong \Z$. The transfer map respects this decomposition and is given by multiplication by $n$ on $H^0(M)$, see \cite[Theorem 2.7]{Dee:REU}. Hence, $K_0(S) \cong \Z[1/n] \oplus G_1$ for some abelian group $G_1$.

For the order structure statement, by \cite[Theorem 9.3]{DeeYas:WieSol}, there is an order-preserving surjective homomorphism
\[\tau: K_0(S) \rightarrow \Z[1/n]. \]
From the definition of $\tau$ (see the discussion before Theorem 9.3 in \cite{DeeYas:WieSol}), we have that it corresponds to the projection map $K_0(S) \cong \Z[1/n] \oplus G_1 \rightarrow \Z[1/n]$. Using the fact that $S$ has unique trace (up to scaling by a positive real number), we have that the map induced by this trace must be $\tau$ (up to scaling by a positive real number). In particular, since $S$ has real rank zero by \cite{DGY:SmaPro}, we have that 
\[ K^+_0(S)= \{ x \in K_0(S) \mid \tau(x)>0 \} \cup \{ 0 \}. \]
It follows from the formula for $\tau$ that 
\[ K^+_0(S)= \{ (a, b) \in \Z[1/n] \oplus G_1 \mid a>0\}\cup \{ (0,0) \}, \]
as required. 

Next, we consider $K_*(U)$. That it has the required decomposition follows in the same as was done for $K_*(S)$, this time using the $K$-homology of $M$, again see \cite[Theorem 2.7]{Dee:REU}. 

For the order structure, the proof is also similar to the case of $K_*(S)$. Now, one uses the inductive limit, 
\[ K_*(U) \cong \varinjlim ( K_*(C^*_r(\pi_1(M))), g_{C^*_r}), \]
the canonical trace on $C^*_r(\pi_1(M))$, and the unique trace on $U$. The details are omitted. 
\end{proof}
\begin{corollary} \label{cor:IsoD}
   Suppose that $M$ is a flat manifold and $g: M \rightarrow M$ is a locally expanding self-cover. Then $S\otimes D \cong U\otimes D$ where $S$ is the stable $C^*$-algebra, $U$ is the unstable $C^*$-algebra, and $D$ is the universal UHF-algebra (i.e., $D$ is the UHF-algebra with $K_0(D)\cong \Q$). 
\end{corollary}
\begin{proof}
    Using the K\"unneth formula, properties of Betti numbers, and \cite[Theorem 2.9]{Dee:REU}, we have that
    \[ K_*(S\otimes D) \cong K_*(S) \otimes \Q \cong K_*(U) \otimes \Q \cong K_*(U\otimes D).\]
    Furthermore, by the previous theorem, the order structures on $K_0(S\otimes D)$ and $K_0(U\otimes D)$ agree. 
    
    Both $S$ and $U$ have real rank zero and are $C^*$-stable. Hence $S\otimes D$ and $U \otimes D$ also have real rank zero and are $C^*$-stable. It follows that $S\otimes D \cong U\otimes D$ because based on the above they have the same Elliott invariant, and these algebras fit within the classification program \cite{DGY:SmaPro, DS:NucDimSmale}. (We note that the Elliott invariant simplifies because we are working with real rank zero $C^*$-algebras). 
\end{proof}
The reader might wonder if the isomorphism in the previous corollary can be improved from $S\otimes D\cong U\otimes D$ to $S \cong U$. The next two examples show that this is not the case, and in fact it is ``typical" that $S \not\cong U$.
\begin{example} \label{Ex:NotIso1}
    Let $S$ and $U$ be the stable and unstable algebras obtained when $M$ is the Klein bottle and $g$ is the natural nine fold cover, see \cite[Example 3.3]{Dee:REU}. Using the methods used in \cite[Example 3.3]{Dee:REU} and the proof of \cite[Theorem 5.6]{Cha:HK}, one has that 
    \[ K_0(S) \cong \Z[1/3] \oplus \Z_2 \hbox{ and } K_1(S) \cong \Z[1/3],  \]
    but 
    \[ K_0(U) \cong \Z[1/3]  \hbox{ and } K_1(U) \cong \Z[1/3] \oplus \Z_2.  \]
    Hence $S \not\cong U$ because their $K$-theory groups are not isomorphic. 
\end{example}
\begin{example} \label{Ex:NotIso2}
    Let $M$ be a three dimensional, orientable, flat manifold with non-trivial torsion in its first homology group. We note that four of the six three dimensional, orientable, flat manifolds have this property (see \cite{Dee:REU} or \cite{Lam:PhD} for example). 

    The homology and cohomology of $M$ are as follows:
\begin{align*}
H_*(M) \cong
\begin{cases} \Z & *=0 \hbox{ or }3, \\
\Z^{b} \oplus T & *=1, \\
\Z^{b} & *=2 \\
\{ 0 \} & \hbox{otherwise,}
\end{cases}
& 
H^*(M) \cong
\begin{cases} \Z & *=0 \hbox{ or }3, \\
\Z^{b}  & *=1, \\
\Z^{b}\oplus T & *=2 \\
\{ 0 \} & \hbox{otherwise,}
\end{cases}
\end{align*}
where $b$ is the first Betti number (which is equal to second Betti number since the Euler characteristic is zero), and $T$ is a non-trivial finite abelian group.

Using this computation of the (co)homology and the fact that the dimension of $M$ is three, we have that the $K$-theory and $K$-homology are of the following form:
\[
K_0(M) \cong \Z^{b+1},\, K_1(M)\cong \Z^{b+1}\oplus T \hbox{ and } K^0(M) \cong \Z^{b+1}\oplus T,\, K^1(M) \cong \Z^{b+1}.
\]
If we take $g$ as in Theorem \ref{mainResultTorsion} and use \cite[Theorem 5.9]{Cha:HK}, then we have that the associated stable and unstable algebras are not isomorphic because the unstable algebra will have torsion in its $K_1$-group, but the stable algebra will have torsion-free $K_1$-group.
\end{example}

\end{document}